\documentclass[11pt]{article}
\usepackage[a4paper,margin=1in]{geometry}
\usepackage{amsmath,amssymb,amsfonts,amsthm}
\usepackage{enumitem}
\usepackage{hyperref}
\usepackage{xcolor}

\newtheorem{theorem}{Theorem}[section]
\newtheorem{lemma}[theorem]{Lemma}
\newtheorem{proposition}[theorem]{Proposition}

\newtheorem{definition}[theorem]{Definition}
\theoremstyle{remark}
\newtheorem{remark}[theorem]{Remark}
\theoremstyle{plain}
\newtheorem{example}[theorem]{Example}

\newcommand{\M}{\mathcal{M}}
\newcommand{\SD}{\mathcal{SD}}
\newcommand{\QD}{\mathcal{QD}}
\newcommand{\D}{\mathcal{D}}
\newcommand{\DS}{\mathcal{D}}

\title{
Semi-Doubly Stochastic Operators and Majorization
on the Preduals of Von Neumann Algebras
}

\author{
Seyed Mahmoud Manjegani$^{1,2}$,
Mehdi Nemati$^{1}$ and Sima Soltani Renani$^{1}$\thanks{Corresponding author.}\\[6pt]
\small $^{1}$Department of Mathematical Sciences, Isfahan University of Technology,\\
\small Isfahan, 84156-83111, Iran\\[3pt]
\small $^{2}$Department of Mathematics and Statistics, University of Regina,\\
\small 3737 Wascana Parkway, Regina, Saskatchewan, S4S 0A2, Canada\\[6pt]
\small \href{mailto:manjgani@iut.ac.ir}{manjgani@iut.ac.ir},
\href{mailto:Seyed.Manjegani@uregina.ca}{Seyed.Manjegani@uregina.ca}\\
\small \href{mailto:m.nemati@iut.ac.ir}{m.nemati@iut.ac.ir},
\href{mailto:simasoltani@iut.ac.ir}{simasoltani@iut.ac.ir}
}

\date{}

\begin{document}

\maketitle

\begin{abstract}
In this paper, we extend the study of semi-doubly stochastic operators and
majorization on classical $L^1$-spaces to the preduals of semifinite von
Neumann algebras. We consider Markov, semi-doubly stochastic, and doubly
stochastic operators on the predual $M_*$, and characterize semi-doubly
stochastic operators in terms of majorization in the sense of Hiai.
For positive elements $x$ and $y$ of $L^1(M,\tau)$, we show that $y$ is
majorized by $x$ if and only if $y$ belongs to the norm closure of the
semi-doubly stochastic orbit of $x$, or equivalently, to the norm closure
of its doubly stochastic orbit. The proof is based on finite-trace corner
approximation and a separation argument. No factoriality or
$\sigma$-finiteness assumption on the algebra is required. These results
extend the earlier work of Manjegani and Moein on semi-doubly stochastic
operators and majorization on $L^1(X,\mu)$ to the noncommutative setting.
As an application, we give a formulation of the generalized Nielsen theorem
for semifinite factors in terms of closed stochastic orbits.
\end{abstract}

\bigskip


\medskip



\section{Introduction}

Majorization is a fundamental concept in matrix analysis, operator theory,
and quantum information theory. It provides a natural framework for
comparing vectors, functions, and operators, and is closely related to
stochastic transformations. In finite dimensions, the classical theorem
of Hardy, Littlewood, and P\'olya states that, for $x,y\in\mathbb{R}^n$,
$x\prec y$ if and only if $x=Dy$ for some doubly stochastic matrix $D$;
see \cite{Bhatia,HardyLittlewoodPolya,MarshallOlkinArnold}. Thus,
majorization admits both an analytic description in terms of decreasing
rearrangements and an operator-theoretic description in terms of
stochastic transformations.

The extension of this principle to infinite-dimensional settings has
been studied in several directions. Mirsky considered infinite doubly
stochastic matrices \cite{Mirsky1963}, while Ryff and Day investigated
doubly stochastic operators and rearrangements on function spaces
\cite{Ryff1963,Day1973}. Chong further developed majorization for
integrable functions on general measure spaces \cite{Chong1974}.
Subsequent work considered doubly stochastic and semi-doubly stochastic
operators on sequence spaces and $L^1$-spaces
\cite{BahramiBayatiManjegani2012,ManjeganiMoein2019}.

In particular, Bahrami, Manjegani, and Moein studied semi-doubly stochastic
operators and their relation to majorization of integrable functions
\cite{Bahrami2021}. Later, Manjegani and Moein developed this theory further
on $L^1(X,\mu)$, where $(X,\mu)$ is a $\sigma$-finite measure space, and
characterized majorization in terms of norm-closed operator orbits
\cite{ManjeganiMoein2023}. The main purpose of the present paper is to
extend this line of research from classical $L^1$-spaces to noncommutative
$L^1$-spaces associated with semifinite von Neumann algebras.

Majorization in the noncommutative setting has also received considerable
attention. Hiai developed a theory of majorization and stochastic maps
on von Neumann algebras using generalized singular values, and studied
spectral relations and unitary mixing in the semifinite setting
\cite{Hiai1987,Hiai1988}. Related results on closed convex hulls of unitary
orbits were obtained by Hiai and Nakamura \cite{HiaiNakamura1991}.
More recently, Huang and Sukochev studied doubly stochastic orbits in
noncommutative $L^1$-spaces and investigated the Alberti--Uhlmann problem
on Hardy--Littlewood--P\'olya majorization
\cite{AlbertiUhlmann,HuangSukochev2021}. Related results on doubly
substochastic maps can also be found in the work of van Luijk et al.
\cite{vanLuijkEtAl2025}.

An important distinction in this theory is that between exact stochastic
orbits and their norm closures. Huang and Sukochev showed that, for
$\sigma$-finite von Neumann algebras equipped with an infinite trace,
majorization does not necessarily imply membership in the exact doubly
stochastic orbit \cite[Theorem~4.6]{HuangSukochev2021}. They also showed
that this obstruction can be overcome by enlarging the algebra
\cite[Theorem~6.2]{HuangSukochev2021}, whereas exact realization on the
original algebra is available in the non-$\sigma$-finite case
\cite[Theorem~6.4]{HuangSukochev2021}.

In the present paper, we approach the problem from the viewpoint of
semi-doubly stochastic operators acting on the predual $M_*$ of a
semifinite von Neumann algebra $M$. Our definition is a noncommutative
counterpart of the definition of semi-doubly stochastic operators on
classical $L^1$-spaces. In particular, we require positivity rather than
complete positivity. The semi-doubly stochastic condition is expressed
through a trace inequality for the Banach adjoint, while the operator
itself preserves the trace of positive elements of the predual.

Our first result characterizes semi-doubly stochastic operators among
Markov operators on $M_*$. More precisely, a Markov operator $T$ is
semi-doubly stochastic if and only if $T(x)\prec x$ for every positive
element $x$ of $L^1(M,\tau)$, where $\prec$ denotes majorization in the
sense of Hiai (Theorem~\ref{thm:sd-characterization}).

Our main result concerns the relation between majorization and stochastic
orbits. For positive elements $x,y\in L^1(M,\tau)$, we prove that $y\prec x$
if and only if $y$ belongs to the $L^1$-norm closure of the semi-doubly
stochastic orbit of $x$. Moreover, this closure coincides with the
$L^1$-norm closure of the doubly stochastic orbit of $x$
(Theorem~\ref{thm:semifinite-stochastic-characterization}). Although the
two exact orbits may differ, their norm closures are therefore equal.

The proof uses finite-trace corner approximation, Hiai's finite-trace
stochastic realization theorem, and a Hahn--Banach separation argument.
We work directly on the original algebra, without assuming factoriality
or $\sigma$-finiteness. In this way, the operator characterization and
the closed-orbit description of majorization are obtained within a
common framework, extending the corresponding theory of semi-doubly
stochastic operators on classical $L^1$-spaces.

The paper is organized as follows. In Section~2, we introduce Markov,
semi-doubly stochastic, and doubly stochastic operators on the predual
and establish the operator characterization of semi-doubly stochastic
operators. Section~3 is devoted to the closed-orbit theorem. Its proof
is based on finite-trace cutdowns, stochastic extensions from finite
corners, rearrangement results in finite algebras, and approximation by
finite spectral test elements. In Section~4, we apply the closed-orbit
theorem to approximate LOCC transformations in semifinite factors.

\section{Stochastic Operators and Majorization}

{\color{black}
In this section, we introduce Markov, doubly stochastic, and
semi-doubly stochastic operators on the preduals of semifinite von
Neumann algebras and discuss their basic properties. We then recall the
notion of majorization and characterize semi-doubly stochastic operators
in terms of majorization. Finally, we give an example illustrating the
difference between the exact semi-doubly stochastic and doubly stochastic
orbits.
}

Let $(M,\tau)$ be a semifinite von Neumann algebra with a faithful
normal semifinite trace. For background on von Neumann algebras, see
\cite{Sakai,TakesakiI}, and for noncommutative integration, see
\cite{Nelson}. We identify the predual $M_*$ with
$L^1(M,\tau)$ through the pairing
$\langle x,a\rangle=\tau(xa)$, where $x\in L^1(M,\tau)$ and $a\in M$.
The positive cone of $L^1(M,\tau)$ is denoted by $L^1(M,\tau)_+$.
For a positive $\tau$-measurable operator $x$, we write $\mu_t(x)$,
$t>0$, for its generalized singular value function; see
\cite{FackKosaki,Hiai1987}.

\begin{definition}\label{def:sd-ds}
Let $T:M_*\to M_*$ be a bounded linear operator.
\begin{enumerate}
\item[\rm(i)] $T$ is said to be \emph{Markov} if it is positive and its
Banach adjoint $T^*:M\to M$ is unital, that is, $T^*(I)=I$.
\item[\rm(ii)] $T$ is said to be \emph{doubly stochastic} if it is Markov,
its adjoint maps $M\cap M_*$ into itself, and $T^*$ preserves the trace
of positive elements; that is,
\[
 T^*(M\cap M_*)\subseteq M\cap M_*,\qquad
 \tau(T^*(a))=\tau(a)
 \quad\bigl(a\in(M\cap M_*)_+\bigr).
\]
\item[\rm(iii)] $T$ is said to be \emph{semi-doubly stochastic} if it is
Markov, its adjoint maps $M\cap M_*$ into itself, and $T^*$ does not
increase the trace of positive elements; that is,
\[
 T^*(M\cap M_*)\subseteq M\cap M_*,\qquad
 \tau(T^*(a))\leq\tau(a)
 \quad\bigl(a\in(M\cap M_*)_+\bigr).
\]
\end{enumerate}
We denote by $\M(M_*)$, $\D(M_*)$ and $\SD(M_*)$ the classes of Markov,
doubly stochastic and semi-doubly stochastic operators on $M_*$,
respectively. It follows immediately from the definitions that
\[
 \D(M_*)\subseteq\SD(M_*)\subseteq\M(M_*).
\]
\end{definition}

\begin{remark}\label{rem:basic-properties}
We shall use the following elementary facts throughout.
\begin{enumerate}
\item[\rm(i)] Every Markov operator $T$ preserves the trace of positive
elements and is a contraction. Indeed, for $x\in L^1(M,\tau)_+$,
\[
 \tau(Tx)=\langle Tx,I\rangle=\langle x,T^*(I)\rangle=\tau(x),
\]
and since $T^*$ is positive and unital, $\|T\|=\|T^*\|=1$.
\item[\rm(ii)] The identity operator is doubly stochastic, and both
$\SD(M_*)$ and $\D(M_*)$ are closed under composition. If $S,T$ are
semi-doubly stochastic, then $(ST)^*=T^*S^*$ is positive and unital, and
for $a\in(M\cap M_*)_+$,
\[
 \tau\bigl(T^*S^*(a)\bigr)\leq\tau\bigl(S^*(a)\bigr)\leq\tau(a);
\]
when $S$ and $T$ are doubly stochastic, equality holds throughout.
\item[\rm(iii)] The word ``semi'' refers to the trace inequality for
the adjoint $T^*$ on the positive elements of $M\cap M_*$. It does not
mean that $T$ loses trace on the positive cone of the predual, since by
(i) every Markov operator preserves that trace.

\end{enumerate}
\end{remark}

We now turn to majorization. For $x,y\in L^1(M,\tau)_+$ we say that $y$
is \emph{weakly majorized} by $x$, and write $y\prec_w x$, if
\[
\int_0^t\mu_s(y)\,ds
\leq
\int_0^t\mu_s(x)\,ds
\quad (t>0).
\]
If in addition $\tau(y)=\tau(x)$, we write $y\prec x$; this is
majorization in the sense of Hiai \cite{Hiai1987,HiaiNakamura1991}.

We shall use the following variational characterization of the Ky Fan integrals, which is a semifinite version of the classical Ky Fan variational principle; see \cite[Proposition~1.1]{HiaiNakamura1991} and \cite[Proposition~2.5 and Remark~A.6]{HuangSukochev2021}.

\begin{proposition}
\label{lem:KyFan}
Let \((M,\tau)\) be a semifinite von Neumann algebra equipped with a faithful normal semifinite trace. If \(x\in L^1(M,\tau)_+\) and \(t>0\), then
\[
\int_0^t\mu_s(x)\,ds
=
\sup\left\{
\tau(ax):
a\in M,\ 0\leq a\leq I,\ \tau(a)\leq t
\right\}.
\]
Consequently, for \(u,v\in L^1(M,\tau)_+\) and \(t>0\),
\[
\left|
\int_0^t\mu_s(u)\,ds
-
\int_0^t\mu_s(v)\,ds
\right|
\leq
\|u-v\|_1.
\]
\end{proposition}

We next establish an operator characterization of semi-doubly stochastic Markov operators.

\begin{theorem}
\label{thm:sd-characterization}
Let \(T:M_*\to M_*\) be a Markov operator. The following conditions are equivalent:
\begin{enumerate}
\item[\rm(i)] \(T\in\SD(M_*)\);
\item[\rm(ii)] \(T(x)\prec x\) for every \(x\in L^1(M,\tau)_+\).
\end{enumerate}
\end{theorem}

\begin{proof}
Assume (i), and fix $x\in L^1(M,\tau)_+$ and $t>0$.
Proposition \ref{lem:KyFan} for positive $L^1$-operators gives
\[
 K_t(Tx):=\int_0^t\mu_s(Tx)\,ds
 =\sup\left\{\tau(aTx):a\in M,\ 0\leq a\leq I,\ \tau(a)\leq t\right\}.
\]
For every admissible $a$, positivity and unitality of $T^*$ give
$0\leq T^*(a)\leq I$. The semi-doubly stochastic condition gives
$\tau(T^*(a))\leq\tau(a)\leq t$. Consequently,
$\tau(aTx)=\tau(T^*(a)x)\leq K_t(x)$.
Taking the supremum shows $K_t(Tx)\leq K_t(x)$ for all $t>0$.
Since $T$ is Markov, $\tau(Tx)=\tau(x)$, proving (ii).

Conversely, assume (ii). Let $a\in(M\cap L^1(M,\tau))_+$.
For every finite-trace projection $e\in M$, the assumption applied to
$e$ gives $T(e)\prec e$. Since
$K_t(T(e))\leq K_t(e)=\min\{t,\tau(e)\}$ for $t>0$,
we have $\|T(e)\|_\infty\leq1$; hence $0\leq T(e)\leq I$.
By duality and positivity,
\[
 \tau(eT^*(a))=\tau(aT(e))\leq\tau(a).
\]
Here $\tau(aT(e))$ is finite because $a\in L^1$ and
$0\leq T(e)\leq I$.
Choose a net of finite-trace projections $e_\alpha\uparrow I$.
Normality of the trace, applied to the positive bounded operator
$T^*(a)$, yields
\[
 \tau(T^*(a))=\lim_\alpha\tau(e_\alpha T^*(a)e_\alpha)
 \leq\tau(a)<\infty.
\]
Thus $T^*(a)\in M\cap L^1(M,\tau)$ and the defining semi-doubly stochastic
inequality holds. This proves (i).
\end{proof}

\begin{remark}
\label{rem:sd-vs-ds}

The equivalence above does not characterize the smaller class
$\DS(M_*)$. For $M=L^\infty([0,\infty))$ with Lebesgue trace,
consider the right-shift operator
$ (Sf)(t)=f(t-1)\,\chi_{[1,\infty)}(t)$.
Its adjoint is $(S^*g)(t)=g(t+1)$. The map $S$ is Markov and
semi-doubly stochastic, but it is not doubly stochastic, since
$S^*\chi_{[0,1]}=0$. This is the classical example from
\cite{Bahrami2021}, retained here to clarify the operator classes.

The shift also shows that the exact orbits differ. Let
$y\in L^1(0,\infty)$ be strictly positive and put $x=Sy$, that is,
$x(t)=y(t-1)$ for $t\geq1$ and $x(t)=0$ for $t<1$. Then $x=S(y)$ with
$S\in\SD(M_*)$, so $x$ lies in the exact semi-doubly stochastic orbit of
$y$ and $x\prec y$ by Theorem~\ref{thm:sd-characterization}. On the other
hand, by \cite[Example~4.1]{HuangSukochev2021} no normal doubly
stochastic map on $L^\infty(0,\infty)$ has an $L^1$-extension taking $y$
to $x$. Alternatively, this follows directly from Definition~\ref{def:sd-ds}:
if $T\in\D(M_*)$ and $T(y)=x$, then, for $a=\chi_{[0,1]}$,
\[
0=\tau(ax)=\tau(T^*(a)y).
\]
Since $y$ is strictly positive and $T^*(a)\geq0$, this implies
$T^*(a)=0$, contradicting $\tau(T^*(a))=\tau(a)=1$.
Thus $x$ does not belong to the exact doubly stochastic orbit of $y$.
\end{remark}

\section{The closed-orbit theorem}
\label{sec:closed-orbit}

{\color{black}
In this section, we state and prove the main result of the paper: the
norm closures of the semi-doubly stochastic and doubly stochastic orbits
coincide with the Hiai-majorization set. The main theorem is stated in
Subsection~\ref{sec:orbit-main}. The preparatory results needed for its
proof are collected in Subsection~\ref{sec:finite-trace-cutdowns}, and
the proof is given in Subsection~\ref{sec:proof-closed-orbit}.
}

\subsection{The main result}
\label{sec:orbit-main}

The following theorem is the principal result of the paper. Although
exact realization by a doubly stochastic operator need not be available
in the infinite semifinite setting, this obstruction disappears after
taking $L^1$-norm closures. In particular, Hiai majorization is recovered
from both the semi-doubly stochastic and the doubly stochastic predual
orbits at the level of norm closure.

\begin{theorem}
\label{thm:semifinite-stochastic-characterization}

Let $x,y\in L^1(M,\tau)_+$. Then the following assertions are equivalent:

\begin{enumerate}
\item[\rm(i)] $y\prec x$;

\item[\rm(ii)]
$y\in\overline{\{T(x):T\in\mathcal{SD}(M_*)\}}^{\|\cdot\|_1}$;

\item[\rm(iii)]
$y\in\overline{\{T(x):T\in\mathcal{D}(M_*)\}}^{\|\cdot\|_1}$.

\end{enumerate}
Consequently,
$
\overline{\{T(x):T\in\mathcal{SD}(M_*)\}}^{\|\cdot\|_1}
=\overline{\{T(x):T\in\mathcal{D}(M_*)\}}^{\|\cdot\|_1}
=\{y\in L^1(M,\tau)_+:y\prec x\}.
$

\end{theorem}

The proof passes from Hiai majorization to stochastic realizations on
the predual by means of finite-trace corner approximation; it is given in
Subsection~\ref{sec:proof-closed-orbit}, after the necessary tools have
been developed.

\begin{remark}\label{rem:closed-orbits-scope}
For $x\in L^1(M,\tau)_+$ write
\[
\begin{aligned}
\mathcal O_{\SD}(x)&=\{T(x):T\in\SD(M_*)\},\\
\mathcal O_{\D}(x)&=\{T(x):T\in\D(M_*)\},\\
\mathcal H(x)&=\{y\in L^1(M,\tau)_+:y\prec x\}.
\end{aligned}
\]
Since $\D(M_*)\subseteq\SD(M_*)$, Theorem~\ref{thm:sd-characterization}
gives $\mathcal O_{\D}(x)\subseteq\mathcal O_{\SD}(x)\subseteq\mathcal H(x)$,
and Theorem~\ref{thm:semifinite-stochastic-characterization} says that
the closures of both orbits are equal to $\mathcal H(x)$:
\[
\overline{\mathcal O_{\D}(x)}^{\,\|\cdot\|_1}
=\overline{\mathcal O_{\SD}(x)}^{\,\|\cdot\|_1}
=\mathcal H(x).
\]
The theorem does not assert that the classes $\D(M_*)$ and $\SD(M_*)$
coincide, which is false by Remark~\ref{rem:sd-vs-ds}, nor that every
$y\prec x$ is the image of $x$ under a single doubly stochastic operator.
It concerns $L^1$-norm closures at a fixed positive element. The exact
orbits $\mathcal O_{\D}(x)$ and $\mathcal O_{\SD}(x)$ can differ, as
Remark~\ref{rem:sd-vs-ds} shows; whether $\mathcal O_{\SD}(x)$ always
equals $\mathcal H(x)$ is not settled here.
\end{remark}

\subsection{Preparatory results}
\label{sec:finite-trace-cutdowns}

We begin with the auxiliary results needed for the finite-corner
reduction in the orbit-density proof. In particular, no majorization
relation between arbitrary compressions $exe$ and $eye$ is assumed. We
construct finite-trace cutdowns that commute with a given positive finite
spectral element, and we record their approximation properties.

\begin{lemma}[Commuting finite-trace cutdowns]
\label{lem:commuting-cutdowns}
Let $a_0=\sum_{k=1}^{m}\alpha_k p_k\in M_+$ be a positive finite spectral
element, where $\alpha_k\ge 0$ and $p_1,\ldots,p_m$ are mutually
orthogonal projections with $\sum_{k=1}^{m}p_k=I$. Then there exists an
increasing net $(e_\lambda)_\lambda$ of projections in $M$ such that
$e_\lambda\uparrow I$, $\tau(e_\lambda)<\infty$ and
$e_\lambda a_0=a_0e_\lambda$ for every $\lambda$, and such that for every
$w\in L^1(M,\tau)$, with $w_\lambda=e_\lambda we_\lambda$ and
$a_\lambda=e_\lambda a_0e_\lambda$:
\begin{enumerate}[label=\textup{(\roman*)}]
\item $w_\lambda\to w$ in $L^1(M,\tau)$;
\item $a_\lambda=a_0e_\lambda=e_\lambda a_0$ and
$\tau(a_\lambda w_\lambda)\to\tau(a_0w)$.
\end{enumerate}
\end{lemma}
\begin{proof}
\emph{Construction.} Since $\tau$ is semifinite, so is its restriction to
$p_kMp_k$. Hence for each $k$ there is an increasing net
$(e_{k,\lambda_k})_{\lambda_k}$ of projections with
$e_{k,\lambda_k}\le p_k$, $\tau(e_{k,\lambda_k})<\infty$ and
$e_{k,\lambda_k}\uparrow p_k$. On the product directed set put
$e_\lambda=\sum_{k=1}^{m}e_{k,\lambda_k}$. The summands are mutually
orthogonal because $e_{k,\lambda_k}\le p_k$, so $e_\lambda$ is a
projection with $\tau(e_\lambda)=\sum_k\tau(e_{k,\lambda_k})<\infty$, the
net is increasing, and $e_\lambda\uparrow\sum_kp_k=I$. Moreover
$p_je_\lambda=e_\lambda p_j=e_{j,\lambda_j}$ for every $j$, so $e_\lambda$
commutes with each $p_j$ and hence with $a_0$.

Proof of (i): Let $w=u|w|$ be the polar decomposition and put
$\xi=u|w|^{1/2}\in L^2(M,\tau)$. By the noncommutative H\"older
inequality,
\[
\|(I-e_\lambda)w\|_1
=\|(I-e_\lambda)\xi\,|w|^{1/2}\|_1
\le\|(I-e_\lambda)\xi\|_2\,\||w|^{1/2}\|_2 ,
\]
and $\|(I-e_\lambda)\xi\|_2^2=\tau\bigl(\xi^*(I-e_\lambda)\xi\bigr)\to0$ by
normality of the trace, since $I-e_\lambda\downarrow0$. Thus
$e_\lambda w\to w$ in $L^1$. Applying this to $w^*$ and using
$\|w(I-e_\lambda)\|_1=\|(I-e_\lambda)w^*\|_1$ gives $we_\lambda\to w$.
Finally
$\|e_\lambda we_\lambda-w\|_1
\le\|e_\lambda(we_\lambda-w)\|_1+\|e_\lambda w-w\|_1
\le\|we_\lambda-w\|_1+\|e_\lambda w-w\|_1\to0$.

Proof of (ii): Since $e_\lambda$ commutes with $a_0$,
$a_\lambda=a_0e_\lambda=e_\lambda a_0$, hence
$a_\lambda w_\lambda=a_0e_\lambda(e_\lambda we_\lambda)=a_0w_\lambda$.
Therefore
$|\tau(a_\lambda w_\lambda)-\tau(a_0w)|=|\tau(a_0(w_\lambda-w))|
\le\|a_0\|\,\|w_\lambda-w\|_1\to0$ by (i).
\end{proof}

We next collect the finite-corner tools used in the orbit-density
argument. They show how a doubly stochastic operator on a finite-trace
corner extends to the whole algebra and how the corresponding trace
pairings compare. No preservation of majorization under arbitrary
compression is assumed.

\begin{lemma}
\label{prop:corner-extension}
Let $e\in M$ be a projection with $\tau(e)<\infty$.
Set $N=eMe$ and $\tau_N=\tau|_N$.
Let $S:N_*\longrightarrow N_*$
be a doubly stochastic operator and put $\Psi=S^*:N\to N$.  Define
\[
\widetilde\Psi(a)
=\Psi(eae)+(I-e)a(I-e),
\qquad a\in M.
\]
Then $\widetilde\Psi:M\to M$ is positive, normal, and unital.  Moreover,
$\widetilde\Psi(M\cap M_*)\subseteq M\cap M_*$
and
\[
\tau(\widetilde\Psi(b))=\tau(b),
\qquad b\in(M\cap M_*)_+.
\]
Consequently its predual map
$T:=\widetilde\Psi_*:M_*\longrightarrow M_*$
belongs to $\mathcal{D}(M_*)$.
If $x_e\in L^1(N,\tau_N)$ and $S(x_e)=z_e$, then, under the canonical
embedding $N_*\hookrightarrow M_*$,
$T(x_e)=z_e$. Moreover, if $x\in L^1(M,\tau)_+$, $x_e=exe$,
$z_e=S(x_e)$ and $a_0\in M$, then
\[
\bigl|\tau(a_0T(x))-\tau(ea_0e\,z_e)\bigr|
\le\|a_0\|\,\|x-x_e\|_1 .
\]

\end{lemma}

\begin{proof}
The compression maps $a\mapsto eae$ and
$a\mapsto(I-e)a(I-e)$ are positive and normal.  Since
$\Psi=S^*$ is positive and normal, $\widetilde\Psi$ is positive and
normal.  Because $S$ is doubly stochastic, $\Psi(e)=e$, and hence
$\widetilde\Psi(I)=\Psi(e)+(I-e)=I$.
Let $b\in(M\cap M_*)_+$.  Since $ebe\in N_+$ and $\Psi$ is trace
preserving on $N_+$,
$\tau(\Psi(ebe))=\tau(ebe)$.
For completeness, the last trace decomposition follows from
traciality: the off-diagonal terms $eb(I-e)$ and $(I-e)be$ have
zero trace (as $b$ is trace-class), so
$\tau(b)=\tau(ebe)+\tau((I-e)b(I-e))$. Therefore
\[
\tau(\widetilde\Psi(b))=\tau(\Psi(ebe))
  +\tau((I-e)b(I-e))=\tau(ebe)+\tau((I-e)b(I-e))=\tau(b).
\]
In particular $\widetilde\Psi(b)$ is trace integrable.  By linearity,
$\widetilde\Psi(M\cap M_*)\subseteq M\cap M_*$.  Since
$T^*=\widetilde\Psi$, the defining conditions of
$\mathcal{D}(M_*)$ are satisfied.

Finally, let $x_e\in N_*$ and $S(x_e)=z_e$.  For every $a\in M$,
\[
\langle T(x_e),a\rangle=\langle x_e,\widetilde\Psi(a)\rangle
=\langle x_e,\Psi(eae)\rangle=\langle S(x_e),eae\rangle=\langle z_e,a\rangle.
\]
Thus $T(x_e)=z_e$.

For the last estimate, note that $z_e=ez_ee$, so
$\tau(a_0z_e)=\tau(ea_0e\,z_e)$. Since $T\in\mathcal D(M_*)$ is a Markov
operator, it is a contraction on $L^1(M,\tau)$ by
Remark~\ref{rem:basic-properties}(i). Hence
\[
\bigl|\tau(a_0T(x))-\tau(ea_0e\,z_e)\bigr|
=\bigl|\tau(a_0T(x-x_e))\bigr|
\le\|a_0\|\,\|x-x_e\|_1 .
\]
\end{proof}

We now turn to rearrangement inequalities in finite von Neumann
algebras. These inequalities provide the estimates needed for the
majorization arguments below, and they lead to the finite-trace
realization of majorization by doubly stochastic operators. We first
recall Hardy's lemma on decreasing weights.

\begin{lemma}[Hardy's lemma]
\label{lem:decreasing-weight}

Let \(f,g,h:[0,\infty)\to[0,\infty)\) be measurable functions, and
assume that \(f\) is decreasing. If
$\int_0^t g(s)\,ds\le\int_0^t h(s)\,ds,~ t>0$,
then
$\int_0^\infty f(s)g(s)\,ds\le\int_0^\infty f(s)h(s)\,ds$,
where the integrals are understood in the extended sense.

\end{lemma}

This is Hardy's lemma; see \cite[Chapter~2, Proposition~3.6]{BennettSharpley}.
The following rearrangement principle provides the optimization formula
needed in the finite-trace setting.

\begin{proposition}
\label{prop:finite-rearrangement}

Let $(N,\tau_N)$ be a finite von Neumann algebra equipped with a
faithful normal finite trace. Let
$a\in N_+,~x\in L^1(N,\tau_N)_+$.
Then
\[
\sup\left\{
\tau_N(az):
z\in L^1(N,\tau_N)_+,\ z\prec x
\right\}
=
\int_0^{\tau_N(I)}\mu_s(a)\mu_s(x)\,ds.
\]
\end{proposition}
\begin{proof}

Set $d=\tau_N(I)$. We first prove the upper estimate. Let
$z\in L^1(N,\tau_N)_+$ satisfy $z\prec x$. By the Hardy--Littlewood
inequality \cite[Theorem~4.2]{FackKosaki},
\[
\tau_N(az)
\le\int_0^d \mu_s(a)\mu_s(z)\,ds.
\]
Since $z\prec x$,
\[
\int_0^t\mu_s(z)\,ds
\le\int_0^t\mu_s(x)\,ds,
\qquad 0<t<d,
\]
and $\tau_N(z)=\tau_N(x)$. As $s\mapsto\mu_s(a)$ is nonnegative and
decreasing, Lemma~\ref{lem:decreasing-weight} gives
\[
\int_0^d\mu_s(a)\mu_s(z)\,ds
\le\int_0^d\mu_s(a)\mu_s(x)\,ds.
\]
Hence
\begin{equation}\label{E11}
\sup_{z\prec x}\tau_N(az)
\le\int_0^d\mu_s(a)\mu_s(x)\,ds.
\end{equation}
We next prove the reverse inequality, first when $a$ is a positive
finite spectral element. Write
\[
a=\sum_{j=1}^m\alpha_jp_j,
\]
where
$\alpha_1>\alpha_2>\cdots>\alpha_m\ge0$,
and $p_1,\ldots,p_m$ are the corresponding mutually orthogonal nonzero
spectral projections with $\sum_{j=1}^m p_j=I$. Set
\[
t_0=0,
\qquad
t_j=\sum_{i=1}^j\tau_N(p_i),
\qquad 1\le j\le m.
\]
Then $0=t_0<t_1<\cdots<t_m=d$ and
\begin{equation}\label{E12}
\mu_s(a)=\alpha_j,
\qquad t_{j-1}\le s<t_j.
\end{equation}
For $1\le j\le m$, define
\[
\beta_j
=
\frac{1}{t_j-t_{j-1}}
\int_{t_{j-1}}^{t_j}\mu_s(x)\,ds
\]
and set
\[
z_0=\sum_{j=1}^m\beta_jp_j.
\]
Since $s\mapsto\mu_s(x)$ is decreasing, the successive averages satisfy
\begin{equation}\label{E13}
\beta_1\ge\beta_2\ge\cdots\ge\beta_m\ge0.
\end{equation}
We determine the generalized singular value function of $z_0$ directly.
For $r\ge0$,
\[
\chi_{(r,\infty)}(z_0)
=
\sum_{\beta_j>r}p_j,
\]
and therefore its distribution function is
\begin{equation}\label{E14}
d_{z_0}(r)
=
\tau_N\!\left(\chi_{(r,\infty)}(z_0)\right)
=
\sum_{\beta_j>r}\tau_N(p_j).
\end{equation}
By \eqref{E13}, the indices for which $\beta_j>r$ form an initial segment.
Using the generalized-inverse definition of $\mu_s$, \eqref{E14} yields
\begin{equation}\label{E15}
\mu_s(z_0)=\beta_j,
\qquad t_{j-1}\le s<t_j,
\end{equation}
up to the irrelevant endpoint values.

We claim that $z_0\prec x$. Let $0<t<d$, and choose $k$ such that
$t_{k-1}\le t<t_k$. By \eqref{E15},
\[
\int_0^t\mu_s(z_0)\,ds
=
\sum_{j=1}^{k-1}\beta_j(t_j-t_{j-1})
+(t-t_{k-1})\beta_k.
\]
By definition of $\beta_j$,
\begin{equation}\label{E16}
\sum_{j=1}^{k-1}\beta_j(t_j-t_{j-1})
=\int_0^{t_{k-1}}\mu_s(x)\,ds.
\end{equation}
If $t>t_{k-1}$, the monotonicity of $\mu_s(x)$ implies that its average
over the whole interval $[t_{k-1},t_k)$ does not exceed its average over
the initial subinterval $[t_{k-1},t)$. Hence
\[
\beta_k
\le
\frac{1}{t-t_{k-1}}
\int_{t_{k-1}}^t\mu_s(x)\,ds,
\]
and therefore
\begin{equation}\label{E17}
(t-t_{k-1})\beta_k
\le
\int_{t_{k-1}}^t\mu_s(x)\,ds.
\end{equation}
When $t=t_{k-1}$, \eqref{E17} is trivial. Combining \eqref{E16} and \eqref{E17} gives
\begin{equation}\label{E18}
\int_0^t\mu_s(z_0)\,ds
\le
\int_0^t\mu_s(x)\,ds.
\end{equation}
Moreover,
\begin{equation}\label{E19}
\tau_N(z_0)=\sum_{j=1}^m\beta_j\tau_N(p_j)
=\sum_{j=1}^m\int_{t_{j-1}}^{t_j}\mu_s(x)\,ds
=\int_0^d\mu_s(x)\,ds=\tau_N(x).
\end{equation}
Thus \eqref{E18} and \eqref{E19} show that $z_0\prec x$.

Finally, using \eqref{E12} and the definition of $\beta_j$,
\[
\tau_N(az_0)
=\sum_{j=1}^m\alpha_j\beta_j\tau_N(p_j)=\sum_{j=1}^m\alpha_j
\int_{t_{j-1}}^{t_j}\mu_s(x)\,ds
=\int_0^d\mu_s(a)\mu_s(x)\,ds.
\]
Since $z_0\prec x$,
\begin{equation*}
\sup_{z\prec x}\tau_N(az)
\ge
\int_0^d\mu_s(a)\mu_s(x)\,ds.
\end{equation*}
Together with \eqref{E11}, this proves the assertion for positive finite
spectral $a$.

Now let $a\in N_+$ be arbitrary. Choose positive finite spectral elements
$a_n\in N_+$ such that $\|a_n-a\|\to0$. For every $z\prec x$,
$\tau_N(z)=\tau_N(x)$, and hence
\[
|\tau_N(az)-\tau_N(a_nz)|
\le
\|a-a_n\|\,\tau_N(x).
\]
Consequently,
\begin{equation*}
\left|
\sup_{z\prec x}\tau_N(az)
-
\sup_{z\prec x}\tau_N(a_nz)
\right|\le\|a-a_n\|\,\tau_N(x),
\end{equation*}
so that
\begin{equation}\label{E22}
\sup_{z\prec x}\tau_N(a_nz)
\longrightarrow
\sup_{z\prec x}\tau_N(az).
\end{equation}
For each $n$, the finite spectral case gives
\begin{equation}\label{E23}
\sup_{z\prec x}\tau_N(a_nz)
=
\int_0^d\mu_s(a_n)\mu_s(x)\,ds.
\end{equation}
Since $\|a_np\|\le\|ap\|+\|a_n-a\|$ for every projection $p$ (and
symmetrically), the definition of the generalized singular values gives
$|\mu_s(a_n)-\mu_s(a)|\le\|a_n-a\|,~ s>0$
(see also \cite[Proposition~1.1(1)]{HiaiNakamura1991}).
Therefore,
\begin{equation}\label{E24}
\left|\int_0^d\mu_s(a_n)\mu_s(x)\,ds
-\int_0^d\mu_s(a)\mu_s(x)\,ds\right|
\le\|a_n-a\|\int_0^d\mu_s(x)\,ds=\|a_n-a\|\,\tau_N(x)
\longrightarrow0.
\end{equation}
Passing to the limit in \eqref{E23}, \eqref{E22} and \eqref{E24}, proves the desired
equality.
\end{proof}

The following bridge records the finite-trace realization input needed
for the stochastic-orbit argument. It is the point at which Hiai's
theorem enters the proof, and the passage to operators on the predual is
made explicit.

\begin{lemma}
\label{prop:finite-trace-duality-bridge}

Let \((N,\tau_N)\) be a finite von Neumann algebra with a faithful
normal finite trace. Suppose that \(u,v\in L^1(N,\tau_N)_+\) satisfy
\(v\prec u\). Then there exists
$S\in\mathcal{D}(N_*)$ such that $S(u)=v$.

\end{lemma}

\begin{proof}
By Hiai's finite-trace stochastic characterization
\cite[Theorem~4.7(1)]{Hiai1987}, there exists a doubly stochastic map
$\Phi:N\to N$ whose canonical $L^1$-extension $\Phi_1$ satisfies
$\Phi_1(u)=v$. The map $\Phi$ is normal: let $0\le b_\alpha\uparrow b$ in
$N$. Positivity gives $0\le\Phi(b_\alpha)\uparrow c\le\Phi(b)$ for some
$c\in N_+$, and since $\tau_N$ is finite and normal and $\Phi$ is trace
preserving,
$\tau_N(c)=\lim_\alpha\tau_N(b_\alpha)=\tau_N(b)=\tau_N(\Phi(b))$.
Faithfulness of $\tau_N$ yields $c=\Phi(b)$. Set $S=\Phi_1$. This is a positive trace-preserving map on
$L^1(N,\tau_N)$, so $S^*(I)=I$. Moreover, for $a\in N_+$,
\[
\tau_N(S^*(a))=\tau_N(aS(I))=\tau_N(a\Phi(I))=\tau_N(a).
\]
Since $\tau_N$ is finite, $N\subset L^1(N,\tau_N)$, and the
integrability condition in Definition~\ref{def:sd-ds} is automatic.
Hence $S\in\mathcal D(N_*)$ and $S(u)=v$.
\end{proof}

We now prove the main approximation step: for a positive finite spectral
test element, majorization can be realized up to an arbitrarily small
error by a doubly stochastic operator on the predual.

The next proposition compares a prescribed trace functional with a
majorization-compatible optimization in a finite-trace corner.
Importantly, compression need not preserve majorization: we do not
assert that $e_\lambda y e_\lambda\prec e_\lambda x e_\lambda$.
Instead, a separate majorized element is selected in the finite corner.

\begin{proposition}
\label{prop:finite-spectral-functional-approximation}

Let $x,y\in L^1(M,\tau)_+$
satisfy $y\prec x$.
Let \(a_0\in M_+\) be a positive finite spectral element. Then, for every
$\varepsilon>0$, there exists $T\in\mathcal{D}(M_*)$
such that
\[
\tau(a_0y)\le \tau(a_0T(x))+\varepsilon.
\]

\end{proposition}

\begin{proof}

Let \((e_\lambda)_\lambda\) be the commuting finite-trace cutdowns
associated with \(a_0\), as in Lemma~\ref{lem:commuting-cutdowns}. Set
$x_\lambda=e_\lambda x e_\lambda$,
$y_\lambda=e_\lambda y e_\lambda$ and 
$a_\lambda=e_\lambda a_0e_\lambda$.
Then
$x_\lambda\to x$ and 
$y_\lambda\to y$
in \(L^1(M,\tau)\), and $a_\lambda=a_0e_\lambda=e_\lambda a_0$.
By Lemma~\ref{lem:commuting-cutdowns}(ii), applied to
\(w=y\), we have
$\tau(a_\lambda y_\lambda)\to \tau(a_0y)$.
Hence, for sufficiently large \(\lambda\),
\begin{equation}\label{E31}
\left|
\tau(a_0y)-\tau(a_\lambda y_\lambda)
\right|
<
\frac{\varepsilon}{5}.
\end{equation}
By the Hardy--Littlewood inequality \cite[Theorem~4.2]{FackKosaki},
\begin{equation}\label{E32}
\tau(a_\lambda y_\lambda)
\le
\int_0^\infty \mu_s(a_\lambda)\mu_s(y_\lambda)\,ds.
\end{equation}
Compression by a projection decreases Ky Fan functionals. Indeed, let
$t>0$ and let $b\in M$ satisfy $0\le b\le I$ and $\tau(b)\le t$. Then
$b'=e_\lambda be_\lambda$ also satisfies $0\le b'\le I$ and
$\tau(b')\le\tau(b)\le t$, and
$\tau(by_\lambda)=\tau(e_\lambda be_\lambda y)=\tau(b'y)$. Taking the
supremum over $b$ and using Proposition~\ref{lem:KyFan} for $y_\lambda$
and for $y$, we obtain
\[
\int_0^t\mu_s(y_\lambda)\,ds
\leq
\int_0^t\mu_s(y)\,ds,
\qquad t>0.
\]
Thus $y_\lambda\prec_w y$; the traces need not agree. Since
\(y\prec x\), we have
$\int_0^t\mu_s(y)\,ds\le\int_0^t\mu_s(x)\,ds$ for all $t>0$, and
therefore
\begin{equation}\label{E33}
\int_0^t\mu_s(y_\lambda)\,ds\le\int_0^t\mu_s(x)\,ds,
\qquad t>0.
\end{equation}
The function \(s\mapsto\mu_s(a_\lambda)\) is a bounded nonnegative
decreasing step function. Hence, by Lemma~\ref{lem:decreasing-weight} and \eqref{E33}, we have
\begin{equation}\label{E34}
\int_0^\infty \mu_s(a_\lambda)\mu_s(y_\lambda)\,ds
\le
\int_0^\infty \mu_s(a_\lambda)\mu_s(x)\,ds.
\end{equation}

We next compare the last integral with the corresponding finite-corner
integral. Since \(a_0\) has finite spectrum and \(e_\lambda\) commutes
with \(a_0\), the function \(s\mapsto\mu_s(a_\lambda)\) is a bounded
decreasing step function. Write it in the form
\[
\mu_s(a_\lambda)
=
\sum_{j=1}^r \gamma_j \chi_{[0,t_j)}(s),
\qquad
\gamma_j\ge0,
\]
with
$\sum_{j=1}^r\gamma_j\le \|a_0\|$.
Using the continuity estimate in Proposition~\ref{lem:KyFan}, we obtain
\[
\begin{aligned}
&
\left|
\int_0^\infty \mu_s(a_\lambda)\mu_s(x)\,ds
-\int_0^{\tau(e_\lambda)}
\mu_s(a_\lambda)\mu_s(x_\lambda)\,ds
\right| \\
&\qquad\le
\sum_{j=1}^r \gamma_j
\left|\int_0^{t_j}\mu_s(x)\,ds
-\int_0^{t_j}\mu_s(x_\lambda)\,ds
\right|  \\
&\qquad\le
\|a_0\|\,\|x-x_\lambda\|_1.
\end{aligned}
\]
Since \(x_\lambda\to x\) in \(L^1(M,\tau)\), for sufficiently large
\(\lambda\),
\begin{equation}\label{E35}
\left|
\int_0^\infty \mu_s(a_\lambda)\mu_s(x)\,ds
-
\int_0^{\tau(e_\lambda)}
\mu_s(a_\lambda)\mu_s(x_\lambda)\,ds
\right|
<
\frac{\varepsilon}{5}.
\end{equation}
Let
$
N_\lambda=e_\lambda M e_\lambda,
$ and
$\tau_\lambda=\tau|_{N_\lambda}.
$
Then \((N_\lambda,\tau_\lambda)\) is a finite von Neumann algebra. For $s<\tau(e_\lambda)$, the generalized
singular values of an element of $N_\lambda$ computed in
$(N_\lambda,\tau_\lambda)$ and in $(M,\tau)$ coincide.
By Proposition~\ref{prop:finite-rearrangement}, there exists
$
z_\lambda\in L^1(N_\lambda,\tau_\lambda)_+
$
such that
$
z_\lambda\prec x_\lambda
$
inside \(N_\lambda\), and
\begin{equation}\label{E36}
\tau(a_\lambda z_\lambda)
>
\int_0^{\tau(e_\lambda)}
\mu_s(a_\lambda)\mu_s(x_\lambda)\,ds
-
\frac{\varepsilon}{5}.
\end{equation}
By Lemma~\ref{prop:finite-trace-duality-bridge}, applied in the finite
von Neumann algebra \(N_\lambda\), there exists
$S_\lambda\in\mathcal{D}((N_\lambda)_*)$
such that $S_\lambda(x_\lambda)=z_\lambda$.
Let
$\Psi_\lambda=S_\lambda^*:N_\lambda\to N_\lambda$.
By Lemma~\ref{prop:corner-extension}, the map
\[
\widetilde{\Psi}_\lambda(b)
=
\Psi_\lambda(e_\lambda b e_\lambda)
+
(I-e_\lambda)b(I-e_\lambda),
\qquad b\in M,
\]
has predual
$T_\lambda=(\widetilde{\Psi}_\lambda)_*\in\mathcal{D}(M_*)$.
By the last assertion of Lemma~\ref{prop:corner-extension},
\[
\left|\tau(a_0T_\lambda(x))-\tau(a_\lambda z_\lambda)\right|
\le\|a_0\|\,\|x-x_\lambda\|_1.
\]
Since \(x_\lambda\to x\) in \(L^1(M,\tau)\), for sufficiently large
\(\lambda\),
\begin{equation}\label{E37}
\left|
\tau(a_0T_\lambda(x))-\tau(a_\lambda z_\lambda)
\right|
<
\frac{\varepsilon}{5}.
\end{equation}
The bounds in \eqref{E31}, \eqref{E35}, and \eqref{E37} hold
for all sufficiently large $\lambda$ along the same directed net.
In particular, the estimate leading to \eqref{E37} is independent of
the choice of the finite-corner realization. Combining \eqref{E31}--\eqref{E37}, we get
$\tau(a_0y)\le\tau(a_0T_\lambda(x))+\varepsilon$.
Taking
$T=T_\lambda$
proves the proposition.
\end{proof}

\subsection{Proof of the closed-orbit theorem}
\label{sec:proof-closed-orbit}

We now prove the principal closed-orbit theorem.

\begin{proof}[Proof of Theorem~\ref{thm:semifinite-stochastic-characterization}]
Since
$\mathcal{D}(M_*)\subseteq\mathcal{SD}(M_*)$,
we have \({\rm (iii)}\Rightarrow{\rm (ii)}\).

 Suppose that
\({\rm (ii)}\) holds. Choose
\((T_n)\subseteq\mathcal{SD}(M_*)\) such that
$T_n(x)\longrightarrow y$ in $L^1(M,\tau)$.
By Theorem~\ref{thm:sd-characterization},
$T_n(x)\prec x$
for every \(n\). Hence, for every \(t>0\),
\[
\int_0^t\mu_s(T_nx)\,ds
\leq
\int_0^t\mu_s(x)\,ds.
\]
By the continuity estimate in Proposition~\ref{lem:KyFan},
\[
\int_0^t\mu_s(T_nx)\,ds
\longrightarrow
\int_0^t\mu_s(y)\,ds.
\]
Moreover, each \(T_n\) is Markov, so
$\tau(T_nx)=\tau(x)$,
and passage to the \(L^1\)-limit yields \(\tau(y)=\tau(x)\).
Thus \(y\prec x\), proving \({\rm (ii)}\Rightarrow{\rm (i)}\).

It remains to prove \({\rm (i)}\Rightarrow{\rm (iii)}\). Assume that
\(y\prec x\); then $\tau(y)=\tau(x)$. If $\tau(x)=0$, then $x=y=0$ by
faithfulness, and there is nothing to prove. So let $\tau(x)>0$ and set
\[
\mathcal O_x^{\rm D}=\{T(x):T\in\mathcal{D}(M_*)\}.
\]
The set \(\mathcal O_x^{\rm D}\) is convex, because $\mathcal D(M_*)$ is
convex. Suppose, toward a contradiction, that
$y\notin\overline{\mathcal O_x^{\rm D}}^{\|\cdot\|_1}$.
By strong Hahn--Banach separation in the real Banach space
\(L^1(M,\tau)_{\rm sa}\), together with \(L^1(M,\tau)^*=M\), there exists
\(a\in M_{\rm sa}\) such that
\[
\tau(ay)>\sup_{T\in\mathcal{D}(M_*)}\tau(aT(x)).
\]
Choose \(\varepsilon>0\) so that
\begin{equation}\label{E41}
\tau(ay)
>\sup_{T\in\mathcal{D}(M_*)}\tau(aT(x))+2\varepsilon.
\end{equation}

\emph{Step 1: reduction to a finite spectral test element.} By the
functional calculus there is a self-adjoint finite spectral element
$b_0\in M$ with $\|a-b_0\|<\varepsilon/(2\tau(x))$. Put
$a_0=b_0+\|b_0\|I$; then $a_0$ is a positive finite spectral element.
Let $T$ be any Markov operator. By
Remark~\ref{rem:basic-properties}(i), $\tau(T(x))=\tau(x)=\tau(y)$, hence
\[
\tau(a_0y)-\tau(a_0T(x))=\tau(b_0y)-\tau(b_0T(x)).
\]
Moreover $\|T(x)\|_1=\tau(T(x))=\tau(x)$ and $\|y\|_1=\tau(x)$, so
$\|y-T(x)\|_1\le2\tau(x)$, and
\[
\bigl|\bigl(\tau(ay)-\tau(aT(x))\bigr)-\bigl(\tau(b_0y)-\tau(b_0T(x))\bigr)\bigr|
=\bigl|\tau\bigl((a-b_0)(y-T(x))\bigr)\bigr|
\le\|a-b_0\|\,\|y-T(x)\|_1<\varepsilon.
\]
Consequently, for every Markov operator $T$,
\begin{equation}\label{E42}
\tau(a_0y)\le\tau(a_0T(x))+\varepsilon
\ \Longrightarrow\
\tau(ay)\le\tau(aT(x))+2\varepsilon.
\end{equation}

\emph{Step 2: approximation.}
Proposition~\ref{prop:finite-spectral-functional-approximation} provides
$T_0\in\mathcal{D}(M_*)$ such that
\[
\tau(a_0y)\leq\tau(a_0T_0(x))+\varepsilon.
\]
By \eqref{E42},
\[
\tau(ay)\leq
\tau(aT_0(x))+2\varepsilon\leq
\sup_{T\in\mathcal{D}(M_*)}\tau(aT(x))+2\varepsilon,
\]
contradicting \eqref{E41}. Therefore
$y\in\overline{\mathcal O_x^{\rm D}}^{\|\cdot\|_1}$, and
\({\rm (i)}\Rightarrow{\rm (iii)}\) follows.
\end{proof}

\section{An Application to Nielsen's Theorem}
\label{sec:nielsen-application}

Manjegani and Moein studied quasi-doubly stochastic operators on $\ell^1$
and discussed their application to Nielsen's theorem
\cite{ManjeganiMoein2019}. In a subsequent paper, they characterized
majorization on $L^1$-spaces over $\sigma$-finite measure spaces in terms
of closed semi-doubly stochastic orbits \cite{ManjeganiMoein2023}.
Here we combine Theorem~\ref{thm:semifinite-stochastic-characterization}
with the generalized Nielsen theorem of van Luijk et al.
\cite{vanLuijkEtAl2025} to express approximate LOCC transformations
(local operations and classical communication) in terms of both
semi-doubly stochastic and doubly stochastic orbits.

Recall that a bipartite system of commuting von Neumann algebras
$(M_A,M_B)$ acting on a Hilbert space $H$ satisfies Haag duality if
$M_A'=M_B$ and $M_B'=M_A$. In particular, if $M\subseteq B(H)$ is a
von Neumann factor, then $(M,M')$ is a bipartite system in Haag duality.

Suppose that $M$ is semifinite with a faithful normal semifinite trace
$\tau$. Each unit vector $\Psi\in H$ induces a normal state on $M$,
called its marginal state on $M$. Under the identification
$M_*=L^1(M,\tau)$, this state has a unique density
$\rho_\Psi\in L^1(M,\tau)_+$ satisfying
\[
\tau(\rho_\Psi a)=\langle a\Psi,\Psi\rangle,\qquad a\in M.
\]
In particular, $\tau(\rho_\Psi)=1$. By approximate LOCC convertibility
we mean that the target pure state can be approximated arbitrarily well
in trace norm by states obtained from the initial pure state through
local operations and classical communication.

\begin{proposition}\label{prop:nielsen-orbits}
Let $M$ be a semifinite von Neumann factor acting on a separable Hilbert
space $H$, equipped with a faithful normal semifinite trace $\tau$.
Let $\Psi,\Phi\in H$ be unit vectors with marginal densities
$\rho_\Psi$ and $\rho_\Phi$ on $M$, respectively. The following
assertions are equivalent:
\begin{enumerate}[label=\textup{(\roman*)}]
\item $\Psi$ can be transformed into $\Phi$ by LOCC to arbitrary
precision in the bipartite system $(M,M')$.
\item $\rho_\Psi\prec\rho_\Phi$.
\item $\rho_\Psi\in\overline{\mathcal O_{\SD}(\rho_\Phi)}^{\,\|\cdot\|_1}$.
\item $\rho_\Psi\in\overline{\mathcal O_{\D}(\rho_\Phi)}^{\,\|\cdot\|_1}$.
\end{enumerate}
\end{proposition}

\begin{proof}
By \cite[Theorems~31 and 42]{vanLuijkEtAl2025}, approximate LOCC
convertibility is equivalent to majorization of the marginal densities.
Thus (i) and (ii) are equivalent. The equivalence of (ii), (iii), and
(iv) follows directly from Theorem~\ref{thm:semifinite-stochastic-characterization}.
\end{proof}
\begin{remark}
{\color{black}Recall that the quasi-doubly stochastic operators on $\ell^1$
introduced in \cite{ManjeganiMoein2019} are precisely the semi-doubly
stochastic operators on $\ell^1$. Indeed, both classes consist of
positive matrix operators whose column sums equal one and whose row
sums are at most one. Thus $\QD(\ell^1)=\SD(\ell^1)$. In what follows,
we use the notation $\SD(\ell^1)$.}

For pure states on a tensor product of separable infinite-dimensional
Hilbert spaces, let $\lambda_\psi$ and $\lambda_\varphi$ denote their
sequences of squared Schmidt coefficients in decreasing order, with
zeros appended in the finite-rank case. The infinite-dimensional
Nielsen theorem, as discussed in \cite{ManjeganiMoein2019}, gives
approximate LOCC convertibility from $\psi$ to $\varphi$ if and only if
$\lambda_\psi\prec\lambda_\varphi$. Taking $M=\ell^\infty(\mathbb N)$
with counting trace in Theorem~\ref{thm:semifinite-stochastic-characterization}
gives the equivalent conditions
\[
\lambda_\psi\in\overline{\{S\lambda_\varphi:S\in \SD(\ell^1)\}}^{\,\|\cdot\|_1}
\quad\Longleftrightarrow\quad
\lambda_\psi\in\overline{\{D\lambda_\varphi:D\in\D(\ell^1)\}}^{\,\|\cdot\|_1},
\]
The first closed-orbit condition
also follows from \cite{ManjeganiMoein2023}. The operators in these
orbit descriptions characterize majorization; they are not themselves
asserted to implement LOCC protocols.
\end{remark}

The following example illustrates the distinction between exact stochastic
orbits and their norm closures in the setting of
Proposition~\ref{prop:nielsen-orbits}. It is a noncommutative analogue of
the construction in Remark~\ref{rem:sd-vs-ds}; see also
\cite[equation~(54) and Example~A.8]{vanLuijkEtAl2025}.

\begin{example}
Let $M=B(\ell^2(\mathbb N))$ with its usual trace, and put
$\rho=\operatorname{diag}(2^{-1},2^{-2},\ldots)$ and
$\sigma=\operatorname{diag}(0,2^{-1},2^{-2},\ldots)$.
The unilateral shift $V$ gives $\sigma=V\rho V^*$, and the map
$x\mapsto VxV^*$ is semi-doubly stochastic. As in
Remark~\ref{rem:sd-vs-ds}, faithfulness of $\rho$ rules out exact
realization by a doubly stochastic operator: if $D(\rho)=\sigma$ and
$p$ is the projection onto the first coordinate, then
$\tau(D^*(p)\rho)=0$ forces $D^*(p)=0$, contrary to $\tau(D^*(p))=1$.
Nevertheless, for $n\geq2$, the unitary $U_n$ defined by
\[
U_ne_j=\begin{cases}
e_{j+1},&1\leq j<n,\\
e_1,&j=n,\\
e_j,&j>n
\end{cases}
\]
induces a doubly stochastic map $x\mapsto U_nxU_n^*$. Direct calculation gives
\[
\|U_n\rho U_n^*-\sigma\|_1
=2^{-n}+\sum_{j=n+1}^{\infty}2^{-j}=2^{1-n}.
\]
Thus the exact-orbit obstruction disappears in trace norm. In particular,
$\rho$ and $\sigma$ have identical decreasing rearrangements, so their
pure-state purifications in the usual tensor-product system are
approximately LOCC convertible in both directions by
Proposition~\ref{prop:nielsen-orbits}.
\end{example}

\section*{Acknowledgements}
This work was supported by the Department of Mathematical Sciences at Isfahan University of Technology.

\end{document}